\documentclass{article}
\usepackage{amsmath, amssymb, amscd, amsthm, amsfonts}
\usepackage{graphicx}
\usepackage{mathrsfs}
\usepackage{hyperref}
\usepackage{color}

\newcommand{\Prob}{\mathbb{P}}
\newcommand{\Ex}{\mathbb{E}}
\newcommand{\Var}{\operatorname{Var}}
\newcommand{\cE}{\mathcal{E}}
\newcommand{\cL}{\mathcal{L}}
\newcommand{\cP}{\mathcal{P}}
\newcommand{\cW}{\mathcal{W}}
\newcommand{\lA}{\mathtt{A}}
\newcommand{\lB}{\mathtt{B}}
\newcommand{\lX}{\mathtt{X}}

\newtheorem{theorem}{Theorem}[section]

\newtheorem{lemma}[theorem]{Lemma}

\newtheorem{conjecture}[theorem]{Conjecture}

\newtheorem{claim}{Claim}

\title{A linear refinement of Jackson's Chv\'atal--Erd\H{o}s condition for Hamilton cycles in digraphs}
\author{Jiangdong Ai\thanks{School of Mathematical Sciences and LPMC, Nankai University, Tianjin 300071, China. {\tt jd@nankai.edu.cn}. Partially supported by the National Natural Science Foundation of China (No. 12522117) and the Fundamental and Interdisciplinary Disciplines Breakthrough Plan of the Ministry of Education of China (JYB2025XDXM207).}
\hspace{2mm}
Yiming Hao\thanks{School of Mathematical Sciences and LPMC, Nankai University, Tianjin 300071, China.\newline {\tt 1120230031@mail.nankai.edu.cn}.}
\hspace{2mm}
Yongtang Shi\thanks{Center for Combinatorics and LPMC, Nankai University, Tianjin 300071, China. {\tt shi@nankai.edu.cn}. Partially supported by the National Natural Science Foundation of China (No. 12431013).}
}

\begin{document}

\maketitle

\begin{abstract}
For a digraph $D$, let $\alpha_2(D)$ be the maximum size of a set of vertices of $D$ no two of which lie on a common directed $2$-cycle. We prove that there exists an absolute constant $C$ such that every digraph $D$ whose connectivity is at least $C\alpha_2(D)$ has a Hamilton cycle. This answers a question of Jackson and provides an analogue of the Chv\'atal--Erd\H{o}s theorem for digraphs which is best possible up to the value of $C$. 


\end{abstract}

\section{Introduction}\label{sec:intro}

All digraphs considered in this paper are finite, have at least one vertex, and have no loops and no parallel arcs, but two vertices $x$ and $y$ may be joined by both arcs $xy$ and $yx$. In this case, we say that $x$ and $y$ form a {\em $2$-cycle}. For a digraph $D$, we use $V(D)$ and $A(D)$ to denote its vertex set and its arc set, respectively. Paths and cycles in digraphs are always directed. A {\em Hamilton cycle} of $D$ is a cycle containing all vertices of $D$, and $D$ is {\em Hamiltonian} if it has a Hamilton cycle. A digraph $D$ is {\em strongly connected} if for every ordered pair $(x,y)$ of vertices of $D$ there is a path from $x$ to $y$ in $D$. For a positive integer $k$, we say that $D$ is {\em $k$-connected} if $|V(D)|\ge k+1$ and $D-X$ is strongly connected for every set $X\subseteq V(D)$ with $|X|<k$. The {\em connectivity} $\kappa(D)$ of $D$ is the largest integer $k$ such that $D$ is $k$-connected, where $\kappa(D)=0$ if $D$ is not $1$-connected. We refer readers to \cite{BJG} for the standard terminology and notation not introduced in this paper.

One of the best known sufficient conditions for a graph to be Hamiltonian is due to Chv\'atal and Erd\H{o}s \cite{CE}. They proved that every graph $G$ on at least three vertices with $\kappa(G)\ge\alpha(G)$ has a Hamilton cycle, where $\kappa(G)$ and $\alpha(G)$ denote the connectivity and the independence number of $G$, respectively. In order to obtain an analogue of this theorem for digraphs, one needs a substitute for the independence number. For a digraph $D$, let $G(D)$ be the graph with vertex set $V(D)$ in which two vertices are adjacent if and only if they form a $2$-cycle in $D$, and let $\alpha_2(D)=\alpha(G(D))$. In other words, $\alpha_2(D)$ is the maximum size of a set of vertices of $D$ no two of which form a $2$-cycle. If $D$ is obtained from a graph $G$ by replacing every edge with a $2$-cycle, then $\kappa(D)=\kappa(G)$ and $\alpha_2(D)=\alpha(G)$. Thus, $\alpha_2$ is a natural extension of the independence number to digraphs.

For a positive integer $a$, let $f_2(a)$ be the least positive integer $k$ such that every $k$-connected digraph $D$ with $\alpha_2(D)\le a$ is Hamiltonian. Jackson \cite{J} proved that $f_2(a)\le 2^a(a+2)!$. In particular, $f_2(a)$ is well defined. He also asked for better bounds and noted that a linear bound might be possible \cite[Problem 4.1]{J}. The following conjecture of Jackson and Ordaz \cite{JO} is stated in this form in the survey of K\"uhn and Osthus \cite[Conjecture 11]{KO}.

\begin{conjecture}\label{conj:JO}
If $D$ is a digraph with $\kappa(D)\ge\alpha_2(D)+1$, then $D$ has a Hamilton cycle.
\end{conjecture}

In other words, Conjecture~\ref{conj:JO} asserts that $f_2(a)\le a+1$ for every $a\ge 1$. In fact, Jackson and Ordaz \cite{JO} conjectured that every digraph $D$ with $\kappa(D)\ge\alpha_2(D)+1$ contains cycles of all lengths from $2$ to $|V(D)|$. This stronger conjecture was recently disproved by Li and Ning \cite{LN}, but Conjecture~\ref{conj:JO} is still open. On the other hand, we have $f_2(a)\ge a$ for every $a\ge 2$. Indeed, let $D$ be the digraph obtained from the complete bipartite graph $K_{a-1,a}$ by replacing every edge with a $2$-cycle. Then $D$ is $(a-1)$-connected and $\alpha_2(D)=a$. However, $D$ has no Hamilton cycle, since every cycle of $D$ contains the same number of vertices from each of the two parts.

Recently, there has been much progress on the upper bound for $f_2(a)$. Ai and Shi \cite{AS} proved that $f_2(a)\le 12000a^2$. Li and Ning \cite{LN} proved the near-linear bound
\[
f_2(a)=O\Bigl(\frac{a(\log a)^4}{(\log\log a)^2}\Bigr).
\]
In this paper, we prove that $f_2(a)$ is linear in $a$.

\begin{theorem}\label{thm:main}
There exists an absolute constant $C$ such that every digraph $D$ with $\kappa(D)\ge C\alpha_2(D)$ has a Hamilton cycle.
\end{theorem}

Clearly, we may assume that $C$ is an integer. Then Theorem~\ref{thm:main} implies that $f_2(a)\le Ca$ for every $a\ge 1$. Together with the lower bound $f_2(a)\ge a$, we obtain $f_2(a)=\Theta(a)$. Thus, Theorem~\ref{thm:main} determines the order of magnitude of $f_2(a)$ and confirms Conjecture~\ref{conj:JO} up to a constant factor. We make no attempt to optimize the constant $C$.

We briefly describe the idea of the proof of Theorem~\ref{thm:main}. Let $A$ and $B$ be two disjoint sets of vertices of a digraph with $|A|=|B|$. A {\em linkage} from $A$ to $B$ is a set of $|A|$ pairwise vertex-disjoint paths, each of which starts at a vertex of $A$ and ends at a vertex of $B$. Note that we do not prescribe which vertex of $A$ is joined to which vertex of $B$. We say that $A$ {\em can be linked} to $B$ if there is a linkage from $A$ to $B$. The proof of Li and Ning \cite{LN} starts with a path cover and merges its paths in pairs in at most $\lceil\log_2\alpha_2(D)\rceil$ rounds. Our approach is different. We first choose the set of first vertices and the set of last vertices of the paths of a path cover. Then we reserve two linkages and a small subdigraph which together allow us to join the paths of the cover into one cycle, no matter which first vertex is joined to which last vertex by these paths. Finally, we use Hall's theorem to find a path cover of exactly the remaining vertices whose paths have the chosen sets of first and last vertices. The $2$-cycles of $D$ provide most of the neighbours which are needed for Hall's condition. The remaining neighbours are provided by the following result, in which no assumption on $\alpha_2$ is made.

\begin{theorem}\label{thm:local}
There exists an absolute constant $K$ such that the following holds. Let $a$ and $k$ be positive integers with $k\ge Ka$, and let $F$ be a digraph with at most $k^2$ vertices and minimum out-degree at least $k$. Then $F$ contains an acyclic subdigraph $L$ and two disjoint sets $P,Q\subseteq V(L)$ with $|P|=|Q|=3a$ such that the following hold.
\begin{itemize}
\item[{\rm (i)}] No arc of $L$ has its head in $P$, and no arc of $L$ has its tail in $Q$.
\item[{\rm (ii)}] For every $P'\subseteq P$ and every $Q'\subseteq Q$ with $|P'|=|Q'|\ge 2a$, there is a linkage from $P'$ to $Q'$ in $L$.
\end{itemize}
\end{theorem}

Note that the same acyclic subdigraph $L$ works for all choices of $P'$ and $Q'$ in (ii). Since $L$ is acyclic, these linkages can be used in the application of Hall's theorem mentioned above without creating cycles. The proof of Theorem~\ref{thm:local} is probabilistic. We consider weighted walks in $F$, and we define admissible walks by recursion on the length so that, for every length and every ordered pair of vertices, the total weight of the admissible walks of this length from the first vertex to the second is suitably bounded. This definition is related to the admissible paths and the good paths of Conlon, Janzer and Lee \cite[Section 6]{CJL}. Then we fix two sets of vertices as the first layer and the last layer, and we assign the remaining vertices to the intermediate layers at random. For every vertex $u$ of the first layer and every vertex $v$ of the last layer which are joined by admissible walks of sufficiently large total weight, we use a second moment argument to bound the probability that all paths from $u$ to $v$ in the resulting layered subdigraph can be destroyed by deleting at most $3a$ other vertices. A related use of squared vertex frequencies appears in the recent proof of Mader's subdivision conjecture by Chang, Cheng, Wang and Wei \cite{CCWW}.

The paper is organized as follows. In Section~\ref{sec:prelim}, we introduce some notation and tools. In Section~\ref{sec:main}, we prove Theorem~\ref{thm:main} assuming Theorem~\ref{thm:local} and a lemma on partitions of highly connected digraphs (Lemma~\ref{lem:part}). We prove Lemma~\ref{lem:part} in Section~\ref{sec:part} and Theorem~\ref{thm:local} in Section~\ref{sec:local}.

\section{Preliminaries}\label{sec:prelim}

For a non-negative integer $n$, let $[n]=\{1,2,\ldots,n\}$. In particular, $[0]=\emptyset$. We use $\ln$ to denote the natural logarithm.

Let $D$ be a digraph. For an arc $xy$ of $D$, we call $x$ its {\em tail} and $y$ its {\em head}, and we also write $x\to y$ and say that $x$ {\em dominates} $y$. For a vertex $v$ of $D$, we use $N_D^+(v)$ and $N_D^-(v)$ to denote the out-neighbourhood and the in-neighbourhood of $v$ in $D$, respectively, and we let $d_D^+(v)=|N_D^+(v)|$ and $d_D^-(v)=|N_D^-(v)|$. For a set $X\subseteq V(D)$, let $N_D^+(X)=\bigcup_{x\in X}N_D^+(x)$. Note that $N_D^+(X)$ may contain vertices of $X$. The minimum out-degree of $D$ is denoted by $\delta^+(D)$. For a set $X\subseteq V(D)$, we use $D[X]$ to denote the subdigraph of $D$ induced by $X$, and we let $D-X=D[V(D)\setminus X]$. A subdigraph $D'$ of $D$ is {\em spanning} if $V(D')=V(D)$. For a graph $G$, the degree of a vertex $v$ of $G$ is denoted by $d_G(v)$, and $G[X]$ and $G-X$ are defined analogously.

A path $v_0v_1\ldots v_t$ {\em starts} at $v_0$ and {\em ends} at $v_t$. The vertices $v_1,\ldots,v_{t-1}$ are its {\em internal vertices} and $t$ is its {\em length}. Paths of length zero are allowed. For two sets $A,B\subseteq V(D)$, a {\em path from $A$ to $B$} is a path which starts at a vertex of $A$ and ends at a vertex of $B$. Recall that, for two disjoint sets $A$ and $B$ with $|A|=|B|$, a linkage from $A$ to $B$ is a set of $|A|$ pairwise vertex-disjoint paths from $A$ to $B$. Note that every vertex of $A$ is the first vertex of exactly one of these paths, and every vertex of $B$ is the last vertex of exactly one of them. We say that a linkage in $D$ is {\em spanning} if every vertex of $D$ is on one of its paths.

A digraph is {\em acyclic} if it has no cycle. An {\em acyclic ordering} of a digraph $D$ is an ordering $v_1,v_2,\ldots,v_n$ of its vertices such that $i<j$ for every arc $v_iv_j$ of $D$. Clearly, a digraph which has an acyclic ordering is acyclic, and it is well known that every acyclic digraph has an acyclic ordering (see \cite{BJG}).

We will use the following simple fact several times. If $D$ is a $k$-connected digraph, then $d_D^+(v)\ge k$ and $d_D^-(v)\ge k$ for every vertex $v$ of $D$. Indeed, if $d_D^+(v)<k$, then $D-N_D^+(v)$ is a digraph on at least two vertices in which $v$ has no out-neighbour. Thus, $D-N_D^+(v)$ is not strongly connected, a contradiction. The proof for the in-degree is similar.

We use the following form of Menger's theorem (see \cite{BJG}).

\begin{theorem}\label{thm:menger}
Let $D$ be a digraph, let $A,B\subseteq V(D)$ and let $s$ be a positive integer. Suppose that for every set $U\subseteq V(D)$ with $|U|<s$, the digraph $D-U$ contains a path from $A\setminus U$ to $B\setminus U$. Then $D$ contains $s$ pairwise vertex-disjoint paths from $A$ to $B$.
\end{theorem}

The following lemma will be used to connect two sets of vertices through a highly connected part of a digraph.

\begin{lemma}\label{lem:link}
Let $k$ be a positive integer, let $D$ be a digraph and let $V'\subseteq V(D)$ be a set such that $D[V']$ is $k$-connected and every vertex of $D$ has at least $k$ out-neighbours and at least $k$ in-neighbours in $V'$. Let $A,B\subseteq V(D)\setminus V'$ be two disjoint sets with $|A|=|B|\le k$. Then $D$ contains a linkage from $A$ to $B$ such that all internal vertices of its paths are in $V'$.
\end{lemma}

\begin{proof}
Let $s=|A|=|B|$. We may assume that $s\ge 1$. Let $D'$ be the digraph with vertex set $A\cup V'\cup B$ whose arcs are the arcs of $D$ from $A$ to $V'$, the arcs of $D[V']$ and the arcs of $D$ from $V'$ to $B$. Let $U\subseteq V(D')$ be a set with $|U|<s$. Then there exist vertices $x\in A\setminus U$ and $y\in B\setminus U$. Since $x$ has at least $k\ge s>|U|$ out-neighbours in $V'$, there is a vertex $x'\in V'\setminus U$ with $x\to x'$. Similarly, there is a vertex $y'\in V'\setminus U$ with $y'\to y$. Since $D[V']$ is $k$-connected and $|U\cap V'|<k$, the digraph $D[V'\setminus U]$ is strongly connected, and so it contains a path from $x'$ to $y'$. Together with the arcs $xx'$ and $y'y$, we obtain a path from $x$ to $y$ in $D'-U$. Thus, by Theorem~\ref{thm:menger}, $D'$ contains $s$ pairwise vertex-disjoint paths from $A$ to $B$. Note that no arc of $D'$ has its head in $A$ or its tail in $B$, and that $D'$ has no arc from $A$ to $B$. Hence, each of these paths has exactly one vertex in $A$ and exactly one vertex in $B$, and all its internal vertices are in $V'$. Since $|A|=|B|=s$, these paths form the desired linkage.
\end{proof}

We also need two standard tools. The first one is a Chernoff bound (see \cite[Theorems 2.1 and 2.8]{JLR}).

\begin{lemma}\label{lem:chernoff}
Let $X$ be the sum of finitely many independent random variables, each of which takes values in $\{0,1\}$, and let $\mu$ be a real number with $0<\mu\le\Ex[X]$. Then
\[
\Prob\bigl(X\le \mu/2\bigr)\le e^{-\mu/8}.
\]
\end{lemma}

The second one is the bound of Caro and Wei on the independence number (see \cite{AlonSpencer}).

\begin{lemma}\label{lem:carowei}
For every graph $G$, we have
\[
\sum_{v\in V(G)}\frac{1}{d_G(v)+1}\le\alpha(G).
\]
\end{lemma}

\section{Proof of Theorem~\ref{thm:main}}\label{sec:main}

In this section, we prove Theorem~\ref{thm:main} assuming Theorem~\ref{thm:local}. We need three lemmas. The first one provides a spanning linkage between two sets of vertices which are chosen in advance.

\begin{lemma}\label{lem:hall}
Let $H$ be a digraph and let $G=G(H)$. Let $S\subseteq V(H)$ be a set which contains a maximum independent set of $G$, let $T$ be a maximum independent set of $G-S$, and let $Z\subseteq V(H)\setminus(S\cup T)$ be a set with $|Z|=|S|-|T|$. Let $d=|Z|$. Suppose that $H-T$ contains an acyclic subdigraph $J$ with $S\cup Z\subseteq V(J)$ such that the following hold.
\begin{itemize}
\item[{\rm (i)}] No arc of $J$ has its head in $S$, and no arc of $J$ has its tail in $Z$.
\item[{\rm (ii)}] Every subset of $S$ of size $d$ can be linked to $Z$ in $J$.
\end{itemize}
Then $H$ has a spanning linkage from $S$ to $T\cup Z$.
\end{lemma}

\begin{proof}
Let $M\subseteq S$ be a maximum independent set of $G$, and let $W=V(H)\setminus(S\cup T\cup Z)$. Since $J$ is acyclic, the digraph $J-(S\cup Z)$ has an acyclic ordering. Note that all vertices of $J-(S\cup Z)$ are in $W$, since $J$ is a subdigraph of $H-T$. Hence, there is an ordering $\sigma$ of $V(H)$ in which the vertices of $S$ come first, the vertices of $W$ come next and the vertices of $T\cup Z$ come last, such that $x$ precedes $y$ in $\sigma$ for every arc $xy$ of $J-(S\cup Z)$. By (i), every arc of $J$ which is not an arc of $J-(S\cup Z)$ has its tail in $S$ and its head in $W\cup Z$, or its tail in $W$ and its head in $Z$. Thus, for every arc $xy$ of $J$, the vertex $x$ precedes $y$ in $\sigma$.

Let $H^*$ be the spanning subdigraph of $H$ whose arc set consists of all arcs of $J$ and of all arcs $xy$ of $H$ such that $xy$ is an edge of $G$, $x$ precedes $y$ in $\sigma$, and $\{x,y\}$ is contained neither in $S$ nor in $T\cup Z$. For every arc $xy$ of $H^*$, the vertex $x$ precedes $y$ in $\sigma$. Hence, $H^*$ is acyclic. Moreover, no arc of $H^*$ has its head in $S$ and no arc of $H^*$ has its tail in $T\cup Z$. Indeed, for the arcs of $J$ this follows from (i) and from the fact that $J$ contains no vertex of $T$. If $xy$ is an arc of $H^*$ which is not in $J$ and $y\in S$, then $x\in S$ since $x$ precedes $y$, which contradicts the definition of $H^*$. Similarly, if $x\in T\cup Z$, then $y\in T\cup Z$, a contradiction again.

\begin{claim}\label{cl:hall}
For every set $X\subseteq S\cup W$, we have $|N_{H^*}^+(X)|\ge|X|$.
\end{claim}

\begin{proof}[Proof of Claim~\ref{cl:hall}]
Let $X_S=X\cap S$ and $X_W=X\cap W$, and let $N=N_{H^*}^+(X)$. Then $N\subseteq W\cup T\cup Z$. Let
\[
U_0=X_W\setminus N\quad\text{and}\quad T_0=T\setminus N.
\]
We first show that $(X_S\cap M)\cup U_0\cup T_0$ is an independent set of $G$. Suppose to the contrary that $xy$ is an edge of $G$ with both ends in this set, where $x$ precedes $y$ in $\sigma$. Since $M$ and $T$ are independent sets of $G$, and since the vertices of $S$ precede the vertices of $W$, which precede the vertices of $T$, we have either $x\in X_S\cap M$ and $y\in U_0\cup T_0$, or $x\in U_0$ and $y\in U_0\cup T_0$. In both cases, we have $x\in X$, and the set $\{x,y\}$ is contained neither in $S$ nor in $T\cup Z$. Thus, $xy$ is an arc of $H^*$ and so $y\in N$, which contradicts the fact that $U_0\cup T_0$ is disjoint from $N$.

Now we estimate $|N|$. Since $U_0\cup T_0$ is an independent set of $G-S$ and $T$ is a maximum independent set of $G-S$, we have $|U_0|+|T_0|\le|T|$. Since $(X_S\cap M)\cup U_0\cup T_0$ is an independent set of $G$ and $M$ is a maximum independent set of $G$, we have $|X_S\cap M|+|U_0|+|T_0|\le|M|$, and so
\[
|U_0|+|T_0|\le|M\setminus X_S|\le|S|-|X_S|.
\]
Recall that $d=|S|-|T|$. Thus, the two inequalities above imply that
\[
|N\cap T|=|T|-|T_0|\ge|U_0|+\max\{0,|X_S|-d\}.
\]
Moreover, by the definition of $U_0$, we have $|N\cap X_W|=|X_W|-|U_0|$.

Let $t=\min\{|X_S|,d\}$. We show that $N$ contains at least $t$ vertices of $(W\setminus X_W)\cup Z$. Since $d\le|S|$, there is a set $S'\subseteq S$ with $|S'|=d$ such that $S'\subseteq X_S$ or $X_S\subseteq S'$. By (ii), there is a linkage from $S'$ to $Z$ in $J$. Exactly $t$ paths of this linkage start at a vertex of $X_S$. Let $R$ be one of these paths. Since $R$ starts at a vertex of $X$ and ends at a vertex of $Z$, which is not in $X$, the path $R$ has a first vertex $y_R$ which is not in $X$. The predecessor of $y_R$ on $R$ is in $X$, and every arc of $J$ is an arc of $H^*$. Thus, $y_R\in N$. Moreover, $y_R\notin S$ by (i), $y_R\notin T$ since $J$ contains no vertex of $T$, and $y_R\notin X_W$. Hence, $y_R\in(W\setminus X_W)\cup Z$. Since the paths of the linkage are pairwise vertex-disjoint, the vertices $y_R$ are distinct.

Note that the sets $T$, $X_W$ and $(W\setminus X_W)\cup Z$ are pairwise disjoint. Therefore,
\[
|N|\ge|U_0|+\max\{0,|X_S|-d\}+|X_W|-|U_0|+\min\{|X_S|,d\}=|X_S|+|X_W|=|X|.
\]
This proves Claim~\ref{cl:hall}.
\end{proof}

Let $\Gamma$ be the bipartite graph whose parts are $S\cup W$ and a disjoint copy $\{y':y\in W\cup T\cup Z\}$ of $W\cup T\cup Z$, in which $x\in S\cup W$ is adjacent to $y'$ if and only if $xy$ is an arc of $H^*$. Both parts of $\Gamma$ have $|S|+|W|=|W|+|T|+|Z|$ vertices. By Claim~\ref{cl:hall} and Hall's theorem, $\Gamma$ has a perfect matching. In other words, there is a bijection $\varphi$ from $S\cup W$ to $W\cup T\cup Z$ such that $x\varphi(x)$ is an arc of $H^*$ for every $x\in S\cup W$. Let $H'$ be the spanning subdigraph of $H$ with arc set $\{x\varphi(x):x\in S\cup W\}$. In $H'$, every vertex of $S$ has out-degree one and in-degree zero, every vertex of $W$ has out-degree one and in-degree one, and every vertex of $T\cup Z$ has out-degree zero and in-degree one. Moreover, $H'$ is acyclic since it is a subdigraph of $H^*$. Hence, $H'$ is the union of $|S|$ pairwise vertex-disjoint paths, each of which starts at a vertex of $S$ and ends at a vertex of $T\cup Z$, and every vertex of $H$ is on one of these paths. Thus, these paths form a spanning linkage from $S$ to $T\cup Z$ in $H$.
\end{proof}

The second lemma allows us to close the paths of a linkage into one cycle without knowing in advance which vertices are joined by these paths.

\begin{lemma}\label{lem:closing}
Let $r\ge 2$ and $a\ge 1$ be integers, and let $F$ be a digraph with $\alpha_2(F)\le a$ and $\delta^+(F)\ge 3r+2a$. Then $F$ contains a subdigraph $B$ with $3r-2$ vertices and two disjoint sets $I,O\subseteq V(B)$ with $|I|=|O|=r$ such that the following holds. Let $D$ be a digraph which contains $B$ as a subdigraph, and let $\cL$ be a linkage from $O$ to $I$ in $D$ such that no internal vertex of a path of $\cL$ is in $V(B)$. Then $D$ has a cycle whose vertex set consists of the vertices of $B$ and the vertices on the paths of $\cL$.
\end{lemma}

\begin{proof}
We first choose distinct vertices $x_0$ and $x_i,y_i,z_i$, $i\in[r-1]$, of $F$ such that for every $i\in[r-1]$, both $x_i$ and $y_i$ are out-neighbours of $x_{i-1}$, and $z_i$ forms a $2$-cycle with each of $x_i$ and $y_i$. Let $x_0$ be an arbitrary vertex of $F$. Let $i\in[r-1]$ and suppose that $x_0$ and $x_j,y_j,z_j$ have been chosen for every $j<i$. These are $3i-2\le 3r-5$ vertices. Let $N$ be the set of out-neighbours of $x_{i-1}$ which are not among them. Then $|N|\ge 3r+2a-(3r-5)>2a$. A graph with maximum degree at most one on $|N|$ vertices has an independent set of size at least $|N|/2>a$. Since the independence number of $G(F)[N]$ is at most $\alpha_2(F)\le a$, the graph $G(F)[N]$ has a vertex of degree at least two. Let $z_i$ be such a vertex, and let $x_i$ and $y_i$ be two neighbours of $z_i$ in $G(F)[N]$.

Let $B$ be the digraph with vertex set $\{x_0\}\cup\{x_i,y_i,z_i:i\in[r-1]\}$ and arc set
\[
\{x_{i-1}x_i,\ x_{i-1}y_i,\ z_ix_i,\ z_iy_i:\ i\in[r-1]\}.
\]
Then $B$ is a subdigraph of $F$ with $3r-2$ vertices. Let
\[
I=\{x_0,z_1,\ldots,z_{r-1}\}\quad\text{and}\quad O=\{y_1,\ldots,y_{r-1},x_{r-1}\}.
\]
Since $r\ge 2$, the sets $I$ and $O$ are disjoint, and $|I|=|O|=r$. Note that the tail of every arc of $B$ is in $V(B)\setminus O$ and the head of every arc of $B$ is in $V(B)\setminus I$.

Now let $D$ and $\cL$ be as in the statement of the lemma. For $i\in[r-1]$, let
\[
M_i^0=\{x_{i-1}x_i,\ z_iy_i\}\quad\text{and}\quad M_i^1=\{x_{i-1}y_i,\ z_ix_i\}.
\]
For a vector $s=(s_1,\ldots,s_{r-1})\in\{0,1\}^{r-1}$, let $D_s$ be the subdigraph of $D$ whose vertex set consists of the vertices of $B$ and the vertices on the paths of $\cL$, and whose arc set consists of the arcs of the paths of $\cL$ and the arcs in $M_1^{s_1}\cup\cdots\cup M_{r-1}^{s_{r-1}}$.

We show that every vertex of $D_s$ has out-degree one and in-degree one in $D_s$. Recall that the paths of $\cL$ are pairwise vertex-disjoint, that they have no internal vertices in $V(B)$, and that $I\cap O=\emptyset$. Hence, in the union of the paths of $\cL$, every internal vertex of a path has out-degree one and in-degree one, every vertex of $O$ has out-degree one and in-degree zero, every vertex of $I$ has out-degree zero and in-degree one, and the vertices of $V(B)\setminus(I\cup O)$ are not on these paths. On the other hand, for every $i\in[r-1]$, the tails of the two arcs of $M_i^{s_i}$ are $x_{i-1}$ and $z_i$, and their heads are $x_i$ and $y_i$. Hence, every vertex of $V(B)\setminus O=\{x_0,\ldots,x_{r-2}\}\cup\{z_1,\ldots,z_{r-1}\}$ is the tail of exactly one arc of $M_1^{s_1}\cup\cdots\cup M_{r-1}^{s_{r-1}}$, every vertex of $V(B)\setminus I=\{x_1,\ldots,x_{r-1}\}\cup\{y_1,\ldots,y_{r-1}\}$ is the head of exactly one of these arcs, and these arcs have no other tails or heads. This proves our assertion. Consequently, $D_s$ is the union of pairwise vertex-disjoint cycles.

Choose $s\in\{0,1\}^{r-1}$ such that the number of cycles of $D_s$ is minimum. We claim that for every $i\in[r-1]$, the two arcs of $M_i^{s_i}$ are on the same cycle of $D_s$. Suppose to the contrary that the two arcs $uv$ and $u'v'$ of $M_i^{s_i}$ are on distinct cycles $C$ and $C'$ of $D_s$, respectively. Let $s'$ be the vector obtained from $s$ by replacing $s_i$ with $1-s_i$. Then $D_{s'}$ is obtained from $D_s$ by replacing the arcs $uv$ and $u'v'$ with the arcs $uv'$ and $u'v$. Since $C-uv$ is a path from $v$ to $u$ and $C'-u'v'$ is a path from $v'$ to $u'$, these two paths together with the arcs $uv'$ and $u'v$ form one cycle, and the other cycles of $D_s$ are cycles of $D_{s'}$. Thus, $D_{s'}$ has fewer cycles than $D_s$, a contradiction.

For $i\in[r-1]$, let $C_i$ be the cycle of $D_s$ which contains the two arcs of $M_i^{s_i}$. Then $C_i$ contains the vertices $x_{i-1}$, $z_i$, $x_i$ and $y_i$. For every $i\in[r-2]$, the vertex $x_i$ is on both $C_i$ and $C_{i+1}$, and so $C_i=C_{i+1}$. Hence, $C_1=\cdots=C_{r-1}$, and this cycle contains all vertices of $B$. Since every path of $\cL$ is contained in one cycle of $D_s$ and starts at a vertex of $B$, this cycle contains all vertices of $D_s$. This completes the proof.
\end{proof}

The third lemma shows that a highly connected digraph can be partitioned into four parts each of which is still highly connected. We prove it in Section~\ref{sec:part}.

\begin{lemma}\label{lem:part}
Let $k$ be a positive integer, let $D$ be a $2049k$-connected digraph with $\alpha_2(D)\le k$, and let $R\subseteq V(D)$ be a set with $|R|\le k$. Then $V(D)\setminus R$ can be partitioned into four sets $V_1,V_2,V_3,V_4$ such that for every $i\in[4]$ the following hold.
\begin{itemize}
\item[{\rm (i)}] The digraph $D[V_i]$ is $k$-connected.
\item[{\rm (ii)}] Every vertex of $D$ has at least $k$ out-neighbours and at least $k$ in-neighbours in $V_i$.
\end{itemize}
\end{lemma}

Now we are ready to prove Theorem~\ref{thm:main}.

\begin{proof}[Proof of Theorem~\ref{thm:main}]
Let $K_0$ be the constant in Theorem~\ref{thm:local}, let $K=\max\{\lceil K_0\rceil,13\}$ and let $C=2049K$. Since $K\ge K_0$, Theorem~\ref{thm:local} also holds with $K$ instead of $K_0$. Let $D$ be a digraph with $\kappa(D)\ge C\alpha_2(D)$. Let $a=\alpha_2(D)$, $k=Ka$ and $G=G(D)$. Then $a\ge 1$ and $D$ is $2049k$-connected. In particular, $D$ has more than $2049k$ vertices, and every vertex of $D$ has out-degree at least $2049k$ and in-degree at least $2049k$.

We first choose the sets of end-vertices. Let $M$ be a maximum independent set of $G$. Then $|M|=a$. Let $S$ be a set of $3a$ vertices of $D$ with $M\subseteq S$, and let $T$ be a maximum independent set of $G-S$. Then $1\le|T|\le a$. Let $d=|S|-|T|=3a-|T|$. Then
\[
2a\le d\le 3a-1.
\]

Next, we choose a digraph which will be used to close a linkage into a cycle. The digraph $D-(S\cup T)$ has minimum out-degree at least $2049k-4a\ge 11a$, and $\alpha_2(D-(S\cup T))\le a$. By Lemma~\ref{lem:closing} with $r=3a$, the digraph $D-(S\cup T)$ contains a subdigraph $B$ with $9a-2$ vertices and two disjoint sets $I,O\subseteq V(B)$ with $|I|=|O|=3a$ which satisfy the conclusion of Lemma~\ref{lem:closing}.

Let $R=V(B)\cup S\cup T$. Then $|R|\le 13a-2\le k$. Since $\alpha_2(D)=a\le k$, by Lemma~\ref{lem:part}, the set $V(D)\setminus R$ can be partitioned into four sets $V_1,V_2,V_3,V_4$ which satisfy (i) and (ii) of Lemma~\ref{lem:part}.

We now show that $D[V_2]$ contains a subdigraph $F$ with at most $k^2$ vertices and minimum out-degree at least $k$. If $|V_2|\le k^2$, then we let $F=D[V_2]$, which has minimum out-degree at least $k$ by (ii) of Lemma~\ref{lem:part}. Suppose that $|V_2|>k^2$. Since $ka+1\le k^2$, there is a set $U\subseteq V_2$ with $|U|=ka+1$. If every subgraph of $G[U]$ with at least one vertex had a vertex of degree less than $k$, then $G[U]$ would have a proper colouring with $k$ colours. Since every independent set of $G$ has at most $a$ vertices, this would imply that $|U|\le ka$, a contradiction. Hence, $G[U]$ has a subgraph $G'$ with minimum degree at least $k$. Let $F$ be the digraph with vertex set $V(G')$ in which $x\to y$ if and only if $xy$ is an edge of $G'$. Since every edge of $G'$ corresponds to a $2$-cycle of $D$, the digraph $F$ is a subdigraph of $D[V_2]$. Moreover, $F$ has at most $ka+1\le k^2$ vertices and minimum out-degree at least $k$.

By Theorem~\ref{thm:local}, $F$ contains an acyclic subdigraph $L$ and two disjoint sets $P,Q\subseteq V(L)$ with $|P|=|Q|=3a$ which satisfy (i) and (ii) of Theorem~\ref{thm:local}. Note that $V(L)\subseteq V_2$. Recall that $V_1$ satisfies (i) and (ii) of Lemma~\ref{lem:part}. Since $S$ and $P$ are disjoint subsets of $V(D)\setminus V_1$ with $|S|=|P|=3a\le k$, by Lemma~\ref{lem:link}, $D$ contains a linkage $\cL_1$ from $S$ to $P$ such that all internal vertices of its paths are in $V_1$. Let $Z$ be a subset of $Q$ with $|Z|=d$, and let $J$ be the union of $L$ and the paths of $\cL_1$. We show that $J$ has the following properties.
\begin{itemize}
\item[{\rm (a)}] $J$ is acyclic.
\item[{\rm (b)}] $S\cup Z\subseteq V(J)\subseteq S\cup V_1\cup V_2$.
\item[{\rm (c)}] No arc of $J$ has its head in $S$, and no arc of $J$ has its tail in $Z$.
\item[{\rm (d)}] Every subset of $S$ of size $d$ can be linked to $Z$ in $J$.
\end{itemize}
Recall that $V(L)\subseteq V_2$, and that all vertices of the paths of $\cL_1$ are in $S\cup V_1$ except for their last vertices, which are in $P$. This implies (b). Consider an ordering of $V(J)$ which starts with the vertices of the paths of $\cL_1$ other than their last vertices, where the vertices of each path are consecutive and appear in the same order as on the path, and which continues with an acyclic ordering of $L$ starting with the vertices of $P$. Such an acyclic ordering of $L$ exists since no arc of $L$ has its head in $P$. For every arc $xy$ of $J$, the vertex $x$ precedes $y$ in this ordering. Thus, (a) holds. Every vertex of $S$ is the first vertex of a path of $\cL_1$ and is not in $L$, and so no arc of $J$ has its head in $S$. Since $Z\subseteq Q$, no arc of $L$ has its tail in $Z$, and the vertices of $Z$ are not on the paths of $\cL_1$ since $Z\subseteq V_2\setminus P$. Thus, (c) holds. Finally, let $S'\subseteq S$ with $|S'|=d$, and let $P'$ be the set of the last vertices of the paths of $\cL_1$ which start at a vertex of $S'$. Since $|P'|=|Z|=d\ge 2a$, by (ii) of Theorem~\ref{thm:local}, there is a linkage from $P'$ to $Z$ in $L$. Since the paths of $\cL_1$ have only their last vertices in $V(L)$, we obtain a linkage from $S'$ to $Z$ in $J$ by extending every path of this linkage with the path of $\cL_1$ which ends at its first vertex. Thus, (d) holds.

By Lemma~\ref{lem:link} applied with $V_3$ and with $V_4$, $D$ contains a linkage $\cL_3$ from $O$ to $S$ such that all internal vertices of its paths are in $V_3$, and a linkage $\cL_4$ from $T\cup Z$ to $I$ such that all internal vertices of its paths are in $V_4$. Here we use that $O$, $S$, $T$ and $I$ are pairwise disjoint subsets of $R$, that $Z\subseteq V_2$, and that $|O|=|S|=|T\cup Z|=|I|=3a\le k$. Let $H$ be the digraph obtained from $D$ by deleting the vertices of $B$ and all internal vertices of the paths of $\cL_3$ and $\cL_4$. Then $S\cup T\cup V_1\cup V_2\subseteq V(H)$, and so $J$ is a subdigraph of $H-T$ by (b).

We apply Lemma~\ref{lem:hall} to $H$, $S$, $T$, $Z$ and $J$. Note that $G(H)$ is an induced subgraph of $G$. Since $M\subseteq S\subseteq V(H)$ and $M$ is a maximum independent set of $G$, the set $S$ contains a maximum independent set of $G(H)$. Since $T\subseteq V(H)\setminus S$ and $T$ is a maximum independent set of $G-S$, the set $T$ is a maximum independent set of $G(H)-S$. Moreover, $Z\subseteq V(H)\setminus(S\cup T)$ and $|Z|=d=|S|-|T|$. By (a), (c) and (d), the digraph $J$ satisfies the remaining assumptions of Lemma~\ref{lem:hall}. Therefore, $H$ has a spanning linkage $\cL_2$ from $S$ to $T\cup Z$.

For every vertex $o\in O$, we follow the path of $\cL_3$ which starts at $o$, then the path of $\cL_2$ which starts at its last vertex, and finally the path of $\cL_4$ which starts at the last vertex of the latter path. These concatenations form a linkage $\cL$ from $O$ to $I$ in $D$, since the internal vertices of the paths of $\cL_3$ and $\cL_4$ are not in $H$ and $V_3\cap V_4=\emptyset$. No internal vertex of a path of $\cL$ is in $V(B)$. Moreover, every vertex of $V(D)\setminus V(B)$ is a vertex of $H$ or an internal vertex of a path of $\cL_3$ or $\cL_4$, and so it is on a path of $\cL$, since $\cL_2$ is a spanning linkage in $H$. By the choice of $B$, $I$ and $O$, the digraph $D$ has a cycle whose vertex set consists of the vertices of $B$ and the vertices on the paths of $\cL$. This cycle is a Hamilton cycle of $D$. This completes the proof of Theorem~\ref{thm:main}.
\end{proof}

\section{Proof of Lemma~\ref{lem:part}}\label{sec:part}

In this section, we prove Lemma~\ref{lem:part}. The proof adapts the exposure argument in the proof of \cite[Lemma 3.1]{LN}.

\begin{proof}[Proof of Lemma~\ref{lem:part}]
Let $H=D-R$ and $h=2048k$. Since $D$ is $2049k$-connected and $|R|\le k$, the digraph $H$ is $h$-connected, and every vertex of $D$ has at least $h$ out-neighbours and at least $h$ in-neighbours in $V(H)$. Moreover, $\alpha(G(H))\le\alpha_2(D)\le k$.

We colour every vertex of $H$ with one of the colours $1,2,3,4$, independently and uniformly at random. For $i\in[4]$, let $V_i$ be the set of vertices of colour $i$. We show that with positive probability the sets $V_1,V_2,V_3,V_4$ satisfy (i) and (ii) of Lemma~\ref{lem:part}. Let $\cE$ be the event that (ii) holds for every $i\in[4]$.

\begin{claim}\label{cl:degree}
The probability that $\cE$ does not occur is at most $8k(h+2)e^{-h/32}$.
\end{claim}

\begin{proof}[Proof of Claim~\ref{cl:degree}]
Fix $i\in[4]$. We only consider out-neighbours, since the proof for in-neighbours is the same. For a vertex $v$ of $D$, let $d_v$ be the number of out-neighbours of $v$ in $V(H)$, and let $X_v$ be the number of out-neighbours of $v$ in $V_i$. Then $d_v\ge h$, and $X_v$ is the sum of $d_v$ independent random variables with values in $\{0,1\}$ and $\Ex[X_v]=d_v/4$. Since $k\le h/8\le d_v/8$, Lemma~\ref{lem:chernoff} with $\mu=d_v/4$ implies that
\[
\Prob(X_v<k)\le\Prob(X_v\le d_v/8)\le e^{-d_v/32}.
\]
If $v\in R$, then this is at most $e^{-h/32}$, and there are at most $k$ such vertices. Now let $v\in V(H)$. Every neighbour of $v$ in $G(H)$ is an out-neighbour of $v$ in $H$, and so $d_v\ge d_{G(H)}(v)$. Since the function $(t+1)e^{-t/32}$ is decreasing for $t\ge 31$ and $d_v\ge h\ge 31$, we have
\[
e^{-d_v/32}=\frac{(d_v+1)e^{-d_v/32}}{d_v+1}\le\frac{(h+1)e^{-h/32}}{d_v+1}\le\frac{(h+1)e^{-h/32}}{d_{G(H)}(v)+1}.
\]
By Lemma~\ref{lem:carowei}, we have
\[
\sum_{v\in V(H)}e^{-d_v/32}\le(h+1)e^{-h/32}\,\alpha(G(H))\le k(h+1)e^{-h/32}.
\]
Thus, the probability that some vertex of $D$ has fewer than $k$ out-neighbours in $V_i$ is at most $k(h+2)e^{-h/32}$. Since there are four choices of $i$, and since the same bound holds for in-neighbours, Claim~\ref{cl:degree} follows.
\end{proof}

Now we turn to the connectivity of the digraphs $D[V_i]$. Fix $i\in[4]$. We say that a vertex of $H$ is {\em red} if it has colour $i$. A {\em bad triple} is a triple $(A,X,B)$ of pairwise disjoint sets with $A\cup X\cup B=V_i$ such that $A$ and $B$ are not empty, $|X|\le k-1$, and $D$ has no arc from $A$ to $B$.

Fix an ordering of $V(H)$. Let $\Sigma$ be the set of all words $w=w_1w_2\cdots w_{2k}$ of length $2k$ over the alphabet $\{\lA,\lX,\lB\}$. Then $|\Sigma|=3^{2k}=9^k$. For every word $w\in\Sigma$, we define a procedure which is called the {\em exploration with $w$}. It exposes vertices of $H$ one by one, where to expose a vertex means to reveal whether it is red. During the exploration, some of the exposed red vertices become {\em centres}, and every centre has a {\em type}, which is $\lA$ or $\lB$. At the beginning, no vertex is exposed and there are no centres. In every step, we do the following.
\begin{itemize}
\item[{\rm (E1)}] If $h/2$ vertices have been exposed, then we stop.
\item[{\rm (E2)}] Otherwise, let $v$ be the first vertex in the ordering which is not exposed and which is not adjacent in $G(H)$ to any centre. If there is no such vertex, then we stop. Otherwise, we expose $v$.
\item[{\rm (E3)}] Suppose that $v$ is red. If all $2k$ letters of $w$ have already been read, then we stop and say that the exploration {\em fails}. Otherwise, we read the first letter of $w$ which has not been read. If this letter is $\lA$ or $\lB$, then $v$ becomes a centre of this type. If this letter is $\lX$, then we call $v$ an {\em $\lX$-vertex}, and if this is the $k$-th letter $\lX$ which has been read, then we stop and say that the exploration fails.
\end{itemize}
We say that the exploration with $w$ is {\em long} if it does not fail and exposes $h/2$ vertices, and that it is {\em short} if it does not fail and exposes fewer than $h/2$ vertices. We will use the following three properties of the exploration with $w$.
\begin{itemize}
\item[{\rm (P1)}] The vertex which is exposed in a step is determined by $w$ and by which of the vertices exposed in the previous steps are red.
\item[{\rm (P2)}] The centres are pairwise non-adjacent in $G(H)$. In particular, there are at most $k$ centres.
\item[{\rm (P3)}] If the exploration is short, then at the end every vertex which is not exposed is adjacent in $G(H)$ to at least one centre.
\end{itemize}
Indeed, (P1) is clear, (P2) follows from (E2) and from $\alpha(G(H))\le k$, and (P3) holds since a short exploration stops in (E2).

We say that a bad triple $(A,X,B)$ {\em agrees} with the exploration with $w$ if the exploration does not fail, every centre of type $\lA$ is in $A$, every centre of type $\lB$ is in $B$, and every $\lX$-vertex is in $X$.

\begin{claim}\label{cl:word}
If there is a bad triple, then there is a word $w\in\Sigma$ such that the exploration with $w$ is long, or the exploration with $w$ is short and some bad triple agrees with it.
\end{claim}

\begin{proof}[Proof of Claim~\ref{cl:word}]
Let $(A,X,B)$ be a bad triple. Consider the procedure which is defined in the same way as the exploration with a word, except that in (E3) no letter is read and the exposed red vertex $v$ becomes a centre of type $\lA$ if $v\in A$, becomes a centre of type $\lB$ if $v\in B$, and is called an $\lX$-vertex if $v\in X$. This procedure never fails. As in (P2), it produces at most $k$ centres. Since all its $\lX$-vertices are in $X$, there are at most $k-1$ of them. For every exposed red vertex, we write down the letter $\lA$, $\lB$ or $\lX$ according to whether this vertex is in $A$, in $B$ or in $X$. We obtain a word $w'$ of length at most $2k-1$ which contains at most $k-1$ letters $\lX$. Let $w$ be a word in $\Sigma$ which starts with $w'$. Then the exploration with $w$ performs exactly the same steps as the procedure above. Thus, it does not fail, and the bad triple $(A,X,B)$ agrees with it. Since an exploration which does not fail is either long or short, Claim~\ref{cl:word} follows.
\end{proof}

\begin{claim}\label{cl:long}
For every $w\in\Sigma$, the probability that the exploration with $w$ is long is at most $e^{-h/64}$.
\end{claim}

\begin{proof}[Proof of Claim~\ref{cl:long}]
Let $\zeta_1,\ldots,\zeta_{h/2}$ be independent random variables with values in $\{0,1\}$ which are independent of the colouring and satisfy $\Prob(\zeta_j=1)=1/4$ for every $j\in[h/2]$. We define random variables $\eta_1,\ldots,\eta_{h/2}$ with values in $\{0,1\}$ as follows. Let $j\in[h/2]$. If the exploration with $w$ exposes at least $j$ vertices, then $\eta_j=1$ if the $j$-th exposed vertex is red, and $\eta_j=0$ otherwise. If the exploration exposes fewer than $j$ vertices, then $\eta_j=\zeta_j$. By (P1), the values of $\eta_1,\ldots,\eta_{j-1}$ determine whether the exploration exposes at least $j$ vertices and, if it does, which vertex is the $j$-th exposed vertex. The colour of this vertex is independent of the colours of the vertices exposed before, and $\zeta_j$ is independent of the colouring and of $\zeta_1,\ldots,\zeta_{j-1}$. Hence, conditional on any values of $\eta_1,\ldots,\eta_{j-1}$, we have $\eta_j=1$ with probability $1/4$. It follows that $\eta_1,\ldots,\eta_{h/2}$ are independent and that the expectation of their sum is $h/8$.

If the exploration is long, then it exposes exactly $h/2$ vertices and a letter of $w$ is read for each exposed red vertex. Thus, in this case we have $\eta_1+\cdots+\eta_{h/2}\le 2k\le h/16$. By Lemma~\ref{lem:chernoff} with $\mu=h/8$, the probability of this event is at most $e^{-h/64}$.
\end{proof}

\begin{claim}\label{cl:short}
For every $w\in\Sigma$, the probability that the exploration with $w$ is short and some bad triple agrees with it is at most $e^{-h/512}$.
\end{claim}

\begin{proof}[Proof of Claim~\ref{cl:short}]
The {\em history} of the exploration with $w$ is the sequence $(u_1,\varepsilon_1),\ldots,(u_m,\varepsilon_m)$, where $u_1,\ldots,u_m$ are the exposed vertices in the order in which they are exposed, and $\varepsilon_j=1$ if $u_j$ is red and $\varepsilon_j=0$ otherwise. Let $\mathfrak{h}=\bigl((u_1,\varepsilon_1),\ldots,(u_m,\varepsilon_m)\bigr)$ be a sequence which is the history of a short exploration with $w$ for at least one colouring, and let $\cE_{\mathfrak{h}}$ be the event that the history of the exploration with $w$ is $\mathfrak{h}$. Since the events $\cE_{\mathfrak{h}}$ are pairwise disjoint, it suffices to show that, conditional on $\cE_{\mathfrak{h}}$, the probability that some bad triple agrees with the exploration with $w$ is at most $e^{-h/512}$.

By (P1), the event $\cE_{\mathfrak{h}}$ occurs if and only if, for every $j\in[m]$, the vertex $u_j$ is red when $\varepsilon_j=1$ and is not red when $\varepsilon_j=0$. Let $U=V(H)\setminus\{u_1,\ldots,u_m\}$. Then, conditional on $\cE_{\mathfrak{h}}$, the colours of the vertices of $U$ are still independent and uniformly distributed. Moreover, on the event $\cE_{\mathfrak{h}}$, the centres, their types and the $\lX$-vertices are determined by $\mathfrak{h}$ and $w$. Let $Z_{\lA}$ and $Z_{\lB}$ be the sets of centres of type $\lA$ and of type $\lB$, respectively, and let $E'$ be the set of exposed vertices which are not centres. Since the exploration is short, we have $|E'|\le m<h/2$.

Suppose that $\cE_{\mathfrak{h}}$ occurs and that a bad triple $(A,X,B)$ agrees with the exploration with $w$. We first observe that the following holds for every red vertex $u\in U$.
\begin{itemize}
\item[$(\ast)$] If $u$ is adjacent in $G(H)$ to a centre of type $\lA$, then $u\in A\cup X$. If $u$ is adjacent in $G(H)$ to a centre of type $\lB$, then $u\in B\cup X$.
\end{itemize}
Indeed, if $u$ is adjacent in $G(H)$ to $z\in Z_{\lA}$, then $z\in A$ and $z\to u$. Since $D$ has no arc from $A$ to $B$, we have $u\notin B$. If $u$ is adjacent in $G(H)$ to $z\in Z_{\lB}$, then $z\in B$ and $u\to z$, and so $u\notin A$.

Next, we show that $Z_{\lA}$ and $Z_{\lB}$ are not empty. Suppose that $Z_{\lB}=\emptyset$. Every exposed red vertex is a centre of type $\lA$, which is in $A$, or an $\lX$-vertex, which is in $X$. Hence, all vertices of $B$ are in $U$. By (P3), every vertex of $B$ is adjacent in $G(H)$ to a centre, which is of type $\lA$. By $(\ast)$, such a vertex is in $A\cup X$. Hence, $B=\emptyset$, a contradiction. Similarly, $Z_{\lA}\neq\emptyset$. Moreover, since $Z_{\lA}\subseteq A$ and $Z_{\lB}\subseteq B$, there is no arc from $Z_{\lA}$ to $Z_{\lB}$.

Therefore, if $Z_{\lA}=\emptyset$, or $Z_{\lB}=\emptyset$, or there is an arc from $Z_{\lA}$ to $Z_{\lB}$, then no bad triple agrees with the exploration with $w$ on the event $\cE_{\mathfrak{h}}$, and there is nothing to prove. Thus, we may assume that $Z_{\lA}$ and $Z_{\lB}$ are not empty and that there is no arc from $Z_{\lA}$ to $Z_{\lB}$. Let $U_{\lA}$ be the set of vertices of $U$ which are adjacent in $G(H)$ to at least one centre of type $\lA$, and let $U_{\lB}=U\setminus U_{\lA}$. By (P3), every vertex of $U_{\lB}$ is adjacent in $G(H)$ to a centre of type $\lB$. Let
\[
A^*=Z_{\lA}\cup U_{\lA}\quad\text{and}\quad B^*=Z_{\lB}\cup U_{\lB}.
\]
Then $A^*$ and $B^*$ are disjoint and $A^*\cup B^*=V(H)\setminus E'$.

We choose arcs $e_1,e_2,\ldots,e_{h/4}$ of $H$ one by one as follows. Let $j\in[h/4]$ and suppose that $e_1,\ldots,e_{j-1}$ have been chosen. Let $U_j$ be the set of vertices of $U$ which are tails or heads of these arcs. Then $|E'\cup U_j|<h/2+2(j-1)<h$. Since $H$ is $h$-connected, the digraph $H-(E'\cup U_j)$ is strongly connected. Its vertex set is the union of the disjoint sets $A^*\setminus U_j$ and $B^*\setminus U_j$, which are not empty since they contain $Z_{\lA}$ and $Z_{\lB}$, respectively. Hence, there is an arc $e_j=p_jq_j$ of $H$ with $p_j\in A^*\setminus U_j$ and $q_j\in B^*\setminus U_j$. Among all such arcs, we choose the one for which the pair $(p_j,q_j)$ comes first in the lexicographic order induced by the fixed ordering of $V(H)$. Let $T_j=\{p_j,q_j\}\cap U$. Since there is no arc from $Z_{\lA}$ to $Z_{\lB}$, the set $T_j$ is not empty. By the choice of the arcs, the sets $T_1,\ldots,T_{h/4}$ are pairwise disjoint. Note that these arcs, and hence the sets $T_1,\ldots,T_{h/4}$, are determined by $\mathfrak{h}$ and $w$.

For $j\in[h/4]$, let $Y_j=1$ if all vertices of $T_j$ are red, and let $Y_j=0$ otherwise. Conditional on $\cE_{\mathfrak{h}}$, the sets $T_1,\ldots,T_{h/4}$ are fixed and pairwise disjoint, and the colours of the vertices of $U$ are independent and uniformly distributed. Hence, conditional on $\cE_{\mathfrak{h}}$, the random variables $Y_1,\ldots,Y_{h/4}$ are independent and $\Prob(Y_j=1\mid\cE_{\mathfrak{h}})=4^{-|T_j|}\ge 1/16$ for every $j\in[h/4]$. Thus, the conditional expectation of their sum is at least $h/64$.

Suppose again that $\cE_{\mathfrak{h}}$ occurs and that a bad triple $(A,X,B)$ agrees with the exploration with $w$. Let $j\in[h/4]$ with $Y_j=1$. Then $p_j$ and $q_j$ are red, since all centres are red. Since $p_j\in A^*$, we have $p_j\in A\cup X$ by $(\ast)$ and by $Z_{\lA}\subseteq A$. Similarly, $q_j\in B\cup X$. Since $D$ has no arc from $A$ to $B$, at least one of $p_j$ and $q_j$ is in $X$. This vertex is not a centre, and so it is in $T_j$. Since the sets $T_j$ are pairwise disjoint, we obtain
\[
Y_1+\cdots+Y_{h/4}\le|X|\le k-1<\frac{h}{128}.
\]
By Lemma~\ref{lem:chernoff} with $\mu=h/64$, the conditional probability of this event is at most $e^{-h/512}$. This proves Claim~\ref{cl:short}.
\end{proof}

By Claims~\ref{cl:word}, \ref{cl:long} and~\ref{cl:short}, and since $|\Sigma|=9^k$, the probability that there is a bad triple is at most $9^k\bigl(e^{-h/64}+e^{-h/512}\bigr)$. Recall that this holds for every $i\in[4]$.

Suppose that $\cE$ occurs and that there is no bad triple for any $i\in[4]$. We show that $V_1,V_2,V_3,V_4$ satisfy (i) and (ii) of Lemma~\ref{lem:part}. Clearly, (ii) holds. Let $i\in[4]$. By (ii), $V_i$ is not empty, and every vertex of $V_i$ has at least $k$ out-neighbours in $V_i$. Hence, $|V_i|\ge k+1$. Suppose that $D[V_i]$ is not $k$-connected. Then there is a set $X\subseteq V_i$ with $|X|\le k-1$ such that $D[V_i]-X$ is not strongly connected. Hence, there are vertices $x,y\in V_i\setminus X$ such that $D[V_i]-X$ contains no path from $x$ to $y$. Let $A$ be the set of vertices $z$ such that $D[V_i]-X$ contains a path from $x$ to $z$, and let $B=V_i\setminus(X\cup A)$. Then $x\in A$, $y\in B$ and $D$ has no arc from $A$ to $B$. Thus, $(A,X,B)$ is a bad triple, a contradiction.

Therefore, by Claim~\ref{cl:degree}, the probability that $V_1,V_2,V_3,V_4$ do not satisfy (i) and (ii) of Lemma~\ref{lem:part} is at most
\[
8k(h+2)e^{-h/32}+4\cdot 9^k\bigl(e^{-h/64}+e^{-h/512}\bigr)
=8k(2048k+2)e^{-64k}+4\bigl(9e^{-32}\bigr)^k+4\bigl(9e^{-4}\bigr)^k .
\]
Since $9e^{-4}<1/6$, the last term is at most $2/3$, and the sum of the first two terms is less than $1/100$ for every $k\ge 1$. Hence, this probability is less than one. This completes the proof of Lemma~\ref{lem:part}.
\end{proof}

\section{Proof of Theorem~\ref{thm:local}}\label{sec:local}

In this section, we prove Theorem~\ref{thm:local}. Let $C_0=2\cdot 10^{13}$, and let $K$ be an integer such that
\[
K\ge 10^4C_0\quad\text{and}\quad 3C_0(2000\ln k)^3\le k\ \text{ for every } k\ge K.
\]
Such an integer exists since $(\ln k)^3/k$ tends to zero as $k$ tends to infinity. For instance, one can take $K=10^{30}$. We prove Theorem~\ref{thm:local} with this constant $K$.

Throughout this section, let $a$ and $k$ be positive integers with $k\ge Ka$, and let $F$ be a digraph with at most $k^2$ vertices and minimum out-degree at least $k$. Retaining exactly $k$ arcs with tail $v$ for every vertex $v$ of $F$ and deleting all other arcs, we may assume that every vertex of $F$ has out-degree exactly $k$. Let $V=V(F)$, and for a vertex $x\in V$, let $N^+(x)=N_F^+(x)$.

A {\em walk} of length $j\ge 0$ in $F$ is a sequence $W=(v_0,v_1,\ldots,v_j)$ of vertices of $F$ such that $v_{i-1}v_i$ is an arc of $F$ for every $i\in[j]$. We say that $W$ is a walk from $v_0$ to $v_j$, and we call $v_1,\ldots,v_{j-1}$ the internal vertices of $W$. A {\em sub-walk} of $W$ is a walk of the form $(v_s,v_{s+1},\ldots,v_t)$ with $0\le s\le t\le j$, and it is {\em proper} if it is not $W$ itself. The {\em weight} of a walk of length $j$ is $k^{-j}$. Since every vertex of $F$ has out-degree $k$, the total weight of the walks of length $j$ which start at a given vertex is one. Note that if a walk is the concatenation of two walks, then its weight is the product of their weights.

Let
\[
\theta=\frac{999}{1000},\quad \rho=\frac{1+\theta}{2}=\frac{1999}{2000},\quad\text{and}\quad b_j=\frac{\theta^{j-1}}{k\bigl(1+(j-1)/1000\bigr)^4}\ \text{ for every integer } j\ge 1.
\]
In particular, $b_1=1/k$. The exponential factor in $b_j$ will force many walks to have the same ends, and the polynomial factor will make certain sums converge.

We define {\em admissible} walks by recursion on the length. Every walk of length zero or one is admissible. Let $j\ge 2$ and suppose that the admissible walks of length less than $j$ have been defined. A walk of length $j$ is a {\em candidate} if all its proper sub-walks are admissible. For $x,y\in V$, let $g_j(x,y)$ be the total weight of the candidates of length $j$ from $x$ to $y$. A candidate of length $j$ from $x$ to $y$ is admissible if $x\ne y$ and $g_j(x,y)\le b_j$. Thus, for given $x$ and $y$, either all candidates of length $j$ from $x$ to $y$ are admissible or none of them is. For $j\ge 0$ and $x,y\in V$, let $f_j(x,y)$ be the total weight of the admissible walks of length $j$ from $x$ to $y$, and let
\[
q_j(x)=\sum_{y\in V}f_j(x,y).
\]
Then $q_0(x)=q_1(x)=1$ for every $x\in V$.

\begin{lemma}\label{lem:adm}
The following hold.
\begin{itemize}
\item[{\rm (i)}] Every sub-walk of an admissible walk is admissible.
\item[{\rm (ii)}] The vertices of an admissible walk are distinct. In other words, every admissible walk is a path.
\item[{\rm (iii)}] For every $j\ge 1$ and all $x,y\in V$, we have $f_j(x,y)\le b_j$.
\item[{\rm (iv)}] For every $j\ge 2$ and all $x,y\in V$, we have
\[
g_j(x,y)\le\frac1k\sum_{u\in N^+(x)}f_{j-1}(u,y)\le b_{j-1}.
\]
\end{itemize}
\end{lemma}

\begin{proof}
(i) An admissible walk of length at least two is a candidate, and so all its proper sub-walks are admissible. Moreover, all walks of length at most one are admissible.

(ii) Let $(v_0,\ldots,v_j)$ be an admissible walk and suppose that $v_s=v_t$ for some $s<t$. By (i), the walk $(v_s,\ldots,v_t)$ is admissible. Its length is at least two, since $F$ has no loops. However, an admissible walk of length at least two starts and ends at distinct vertices, a contradiction.

(iii) We have $f_1(x,y)=1/k=b_1$ if $xy$ is an arc of $F$, and $f_1(x,y)=0$ otherwise. Let $j\ge 2$. If $x\ne y$ and $g_j(x,y)\le b_j$, then $f_j(x,y)=g_j(x,y)\le b_j$. Otherwise, $f_j(x,y)=0$.

(iv) Let $(x,u,v_2,\ldots,v_j)$ be a candidate of length $j$ from $x$ to $y$. Then $u\in N^+(x)$, and $(u,v_2,\ldots,v_j)$ is an admissible walk of length $j-1$ from $u$ to $y$ whose weight is $k$ times the weight of the candidate. This implies the first inequality. The second inequality follows from (iii) and from $|N^+(x)|=k$.
\end{proof}

The next lemma contains the properties of the numbers $b_j$ that we need.

\begin{lemma}\label{lem:numbers}
The following hold.
\begin{itemize}
\item[{\rm (i)}] For every $j\ge 1$, we have $b_{j+1}\ge 0.995\,b_j$.
\item[{\rm (ii)}] For all integers $i$ and $j$ with $0<i<j$, we have
\[
b_ib_{j-i}\le\frac{C_0}{k}\cdot\frac{b_j}{\bigl(1+\min\{i,j-i\}\bigr)^4}.
\]
\item[{\rm (iii)}] We have $\sum_{s\ge 1}\rho^{-s}b_s\le 2000/k$.
\item[{\rm (iv)}] For every integer $\ell\ge 2$, we have
\[
\sum_{i=1}^{\ell-1}\bigl(1+\min\{i,\ell-i\}\bigr)^{-2}\le 2\quad\text{and}\quad\sum_{i=1}^{\ell-1}\bigl(1+\min\{i,\ell-i\}\bigr)^{-4}\le\frac12.
\]
\end{itemize}
\end{lemma}

\begin{proof}
(i) We have
\[
\frac{b_{j+1}}{b_j}=\theta\Bigl(\frac{999+j}{1000+j}\Bigr)^4\ge\theta\Bigl(1-\frac{1}{1001}\Bigr)^4\ge\frac{999}{1000}\Bigl(1-\frac{4}{1001}\Bigr)>0.995.
\]

(ii) Let $n_1=\min\{i,j-i\}$ and $n_2=\max\{i,j-i\}$. Then $n_1+n_2=j$, and so $999+j\le 2(999+n_2)$. Moreover, $999+n_1\ge 1+n_1$. Thus,
\[
\frac{b_ib_{j-i}}{b_j}=\frac{1}{\theta k}\Bigl(\frac{1000(999+j)}{(999+n_1)(999+n_2)}\Bigr)^4\le\frac{1}{\theta k}\Bigl(\frac{2000}{1+n_1}\Bigr)^4\le\frac{C_0}{k(1+n_1)^4},
\]
where the last inequality holds since $2000^4/\theta<2\cdot 10^{13}=C_0$.

(iii) Since $b_s\le\theta^{s-1}/k$ and $\rho-\theta=1/2000$, we have
\[
\sum_{s\ge 1}\rho^{-s}b_s\le\frac{1}{k\rho}\sum_{s\ge 0}\Bigl(\frac{\theta}{\rho}\Bigr)^s=\frac{1}{k(\rho-\theta)}=\frac{2000}{k}.
\]

(iv) For every integer $n\ge 2$, there are at most two indices $i\in[\ell-1]$ with $1+\min\{i,\ell-i\}=n$. Moreover,
\[
\sum_{n\ge 2}\frac{1}{n^2}\le\sum_{n\ge 2}\frac{1}{n(n-1)}=1\quad\text{and}\quad\sum_{n\ge 2}\frac{1}{n^4}\le\frac14\sum_{n\ge 2}\frac{1}{n^2}\le\frac14.
\]
This implies both inequalities.
\end{proof}

The following lemma is the first main step of the proof. It shows that for some vertex $x$ and some length, many vertices can be reached from $x$ by candidates of large total weight.

\begin{lemma}\label{lem:heavy}
There exist an integer $\ell$ with $1\le\ell\le 2000\ln k$, a vertex $x\in V$ and a set $Y\subseteq V\setminus\{x\}$ with $|Y|=4a$ such that $g_{\ell+1}(x,y)>b_{\ell+1}$ for every $y\in Y$.
\end{lemma}

\begin{proof}
Let $m=\lfloor 2000\ln k\rfloor$. We first show that
\[
\rho^m>k\theta^{m-1}.
\]
Note that $\rho/\theta=1+1/1998$ and $1/\theta=1+1/999$. Since $t/(1+t)<\ln(1+t)<t$ for every $t>0$, we have $\ln(\rho/\theta)>1/1999$ and $\ln(1/\theta)<1/999$. Since $m>2000\ln k-1$ and $\ln k\ge\ln K>4$, we obtain
\[
m\ln\frac{\rho}{\theta}>\frac{2000\ln k-1}{1999}=\ln k+\frac{\ln k-1}{1999}>\ln k+\frac{1}{999}>\ln k+\ln\frac{1}{\theta}.
\]
Thus, $(\rho/\theta)^m>k/\theta$, which is equivalent to the desired inequality.

Suppose to the contrary that for every integer $j$ with $2\le j\le m$ and every vertex $z\in V$, there are fewer than $4a$ vertices $y\ne z$ with $g_j(z,y)>b_j$. We say that a candidate is {\em rejected} if it is not admissible. For $j\ge 2$ and $z\in V$, let $r_j(z)$ be the total weight of the rejected candidates of length $j$ which start at $z$. A candidate of length $j$ from $z$ to $y$ is rejected if and only if $y=z$ or $g_j(z,y)>b_j$. For $2\le j\le m$, there are at most $4a$ such vertices $y$, and for each of them the total weight of the candidates of length $j$ from $z$ to $y$ is $g_j(z,y)\le b_{j-1}$ by (iv) of Lemma~\ref{lem:adm}. Hence,
\[
r_j(z)\le 4ab_{j-1}\quad\text{for every } z\in V \text{ and every } 2\le j\le m.
\]

\begin{claim}\label{cl:growth}
For every $x\in V$ and every $i\in[m]$, we have $q_i(x)\ge\rho\,q_{i-1}(x)$.
\end{claim}

\begin{proof}[Proof of Claim~\ref{cl:growth}]
We use induction on $i$. For $i=1$, the claim holds since $q_0(x)=q_1(x)=1$. Let $2\le i\le m$ and suppose that the claim holds for all smaller values of $i$. Let $\cW$ be the set of walks $(v_0,v_1,\ldots,v_i)$ of length $i$ with $v_0=x$ such that $(v_0,\ldots,v_{i-1})$ is admissible. Since every vertex of $F$ has out-degree $k$, the total weight of $\cW$ is $q_{i-1}(x)$. By (i) of Lemma~\ref{lem:adm}, every admissible walk of length $i$ which starts at $x$ is in $\cW$. Thus, $q_{i-1}(x)-q_i(x)$ is the total weight of the walks in $\cW$ which are not admissible.

Let $W=(v_0,\ldots,v_i)$ be a walk in $\cW$ which is not admissible. For $0\le t\le i$, let $W_t=(v_{i-t},\ldots,v_i)$. Then $W_0$ and $W_1$ are admissible and $W_i=W$ is not. Let $j$ be the smallest index such that $W_j$ is not admissible. Then $2\le j\le i$. We show that $W_j$ is a candidate. Every proper sub-walk of $W_j$ is a sub-walk of $(v_0,\ldots,v_{i-1})$ or a sub-walk of $W_{j-1}$. The first of these two walks is admissible by the definition of $\cW$, and the second one is admissible by the choice of $j$. Hence, by (i) of Lemma~\ref{lem:adm}, every proper sub-walk of $W_j$ is admissible. Thus, $W_j$ is a rejected candidate of length $j$ which starts at $v_{i-j}$. Moreover, $(v_0,\ldots,v_{i-j})$ is an admissible walk of length $i-j$ from $x$ to $v_{i-j}$. Note that $W$ is the concatenation of this walk and $W_j$. Therefore,
\[
q_{i-1}(x)-q_i(x)\le\sum_{j=2}^{i}\sum_{z\in V}f_{i-j}(x,z)\,r_j(z)\le 4a\sum_{j=2}^{i}b_{j-1}\,q_{i-j}(x).
\]
By the induction hypothesis, we have $q_{i-1}(x)\ge\rho^{j-1}q_{i-j}(x)$ for every $j\in[i]$. Thus, by (iii) of Lemma~\ref{lem:numbers},
\[
q_{i-1}(x)-q_i(x)\le 4a\,q_{i-1}(x)\sum_{j=2}^{i}\rho^{-(j-1)}b_{j-1}\le\frac{8000a}{k}\,q_{i-1}(x)\le(1-\rho)\,q_{i-1}(x),
\]
where the last inequality holds since $k\ge Ka$, $K\ge 1.6\cdot 10^7$ and $1-\rho=1/2000$. This proves Claim~\ref{cl:growth}.
\end{proof}

Let $x\in V$. By Claim~\ref{cl:growth}, we have $q_m(x)\ge\rho^m$. On the other hand, since $|V|\le k^2$, by (iii) of Lemma~\ref{lem:adm} we have
\[
q_m(x)=\sum_{y\in V}f_m(x,y)\le k^2b_m\le k\theta^{m-1}<\rho^m,
\]
a contradiction. Hence, there exist an integer $j$ with $2\le j\le m$ and a vertex $x$ such that at least $4a$ vertices $y\ne x$ satisfy $g_j(x,y)>b_j$. Since $j-1\le m-1\le 2000\ln k$, the lemma follows by taking $\ell=j-1$ and by letting $Y$ be a set of $4a$ such vertices.
\end{proof}

For the rest of this section, we fix $\ell$, $x$ and $Y$ as in Lemma~\ref{lem:heavy}.

\begin{lemma}\label{lem:XY}
There is a set $X\subseteq N^+(x)\setminus Y$ with $|X|=4a$ such that $f_\ell(u,v)\ge b_\ell/2$ for all but at most $a^2/2$ pairs $(u,v)\in X\times Y$.
\end{lemma}

\begin{proof}
Let $v\in Y$, and let $n_v$ be the number of vertices $u\in N^+(x)$ with $f_\ell(u,v)<b_\ell/2$. By the choice of $Y$ and by (iii) and (iv) of Lemma~\ref{lem:adm}, we have
\[
b_{\ell+1}<g_{\ell+1}(x,v)\le\frac1k\sum_{u\in N^+(x)}f_\ell(u,v)\le\frac1k\Bigl(n_v\cdot\frac{b_\ell}{2}+(k-n_v)b_\ell\Bigr)=\Bigl(1-\frac{n_v}{2k}\Bigr)b_\ell.
\]
Since $b_{\ell+1}\ge 0.995\,b_\ell$ by (i) of Lemma~\ref{lem:numbers}, we obtain $n_v<k/100$.

Let $N'=N^+(x)\setminus Y$. Then $|N'|\ge k-4a\ge k/2\ge 4a$. By the above, there are at most $4a\cdot k/100$ pairs $(u,v)\in N'\times Y$ with $f_\ell(u,v)<b_\ell/2$. For $u\in N'$, let $t_u$ be the number of vertices $v\in Y$ such that $f_\ell(u,v)<b_\ell/2$, and let $X$ be a set of $4a$ vertices of $N'$ with the smallest values of $t_u$. Then
\[
\sum_{u\in X}t_u\le\frac{4a}{|N'|}\sum_{u\in N'}t_u\le\frac{8a}{k}\cdot\frac{4ak}{100}<\frac{a^2}{2}.
\]
Thus, $f_\ell(u,v)<b_\ell/2$ for fewer than $a^2/2$ pairs $(u,v)\in X\times Y$. This completes the proof.
\end{proof}

For the rest of this section, we also fix $X$ as in Lemma~\ref{lem:XY}. Note that $X$ and $Y$ are disjoint. Let $V^\circ=V\setminus(X\cup Y)$. We say that a pair $(u,v)\in X\times Y$ is {\em heavy} if $f_\ell(u,v)\ge b_\ell/2$, and {\em light} otherwise. Thus, at most $a^2/2$ pairs are light. For a heavy pair $(u,v)$, let $\cP(u,v)$ be the set of admissible walks of length $\ell$ from $u$ to $v$ all of whose internal vertices are in $V^\circ$, and let $f(u,v)$ be the total weight of $\cP(u,v)$. By (ii) of Lemma~\ref{lem:adm}, every member of $\cP(u,v)$ is a path.

\begin{lemma}\label{lem:avoid}
For every heavy pair $(u,v)$, we have $f(u,v)\ge b_\ell/3$.
\end{lemma}

\begin{proof}
If $\ell=1$, then $f(u,v)=f_1(u,v)\ge b_1/2$. Thus, we may assume that $\ell\ge 2$. Let $(v_0,\ldots,v_\ell)$ be an admissible walk from $u$ to $v$ which is not in $\cP(u,v)$. Then $v_i=z$ for some $i\in[\ell-1]$ and some $z\in X\cup Y$. By (i) of Lemma~\ref{lem:adm}, $(v_0,\ldots,v_i)$ is an admissible walk of length $i$ from $u$ to $z$, and $(v_i,\ldots,v_\ell)$ is an admissible walk of length $\ell-i$ from $z$ to $v$. Thus, for given $i$ and $z$, the total weight of such walks is at most $f_i(u,z)f_{\ell-i}(z,v)\le b_ib_{\ell-i}$ by (iii) of Lemma~\ref{lem:adm}. Since $|X\cup Y|=8a$, by (ii) and (iv) of Lemma~\ref{lem:numbers} we obtain
\[
f_\ell(u,v)-f(u,v)\le 8a\sum_{i=1}^{\ell-1}b_ib_{\ell-i}\le\frac{8aC_0}{k}\,b_\ell\sum_{i=1}^{\ell-1}\bigl(1+\min\{i,\ell-i\}\bigr)^{-4}\le\frac{4C_0a}{k}\,b_\ell\le\frac{b_\ell}{2500},
\]
where the last inequality holds since $k\ge Ka$ and $K\ge 10^4C_0$. Since $(u,v)$ is heavy, we have $f(u,v)\ge b_\ell/2-b_\ell/2500\ge b_\ell/3$.
\end{proof}

Let $L$ be a subdigraph of $F$ with $X\cup Y\subseteq V(L)$. We say that a pair $(u,v)\in X\times Y$ is {\em bad in $L$} if there is a set $U\subseteq V(L)\setminus\{u,v\}$ with $|U|\le 3a$ such that $L-U$ contains no path from $u$ to $v$.

Suppose that $\ell\ge 2$. A {\em layering} is a function $\lambda\colon V\to\{0,1,\ldots,\ell\}$ such that $\lambda(z)=0$ for every $z\in X$, $\lambda(z)=\ell$ for every $z\in Y$, and $\lambda(z)\in[\ell-1]$ for every $z\in V^\circ$. For a layering $\lambda$, let $L_\lambda$ be the spanning subdigraph of $F$ whose arcs are the arcs $yz$ of $F$ with $\lambda(z)=\lambda(y)+1$. Since $\lambda$ increases along every arc of $L_\lambda$, the digraph $L_\lambda$ is acyclic, no arc of $L_\lambda$ has its head in $X$, and no arc of $L_\lambda$ has its tail in $Y$. For $i\in[\ell-1]$, let
\[
\omega_i=\bigl(1+\min\{i,\ell-i\}\bigr)^{-2},\quad \Omega=\sum_{i=1}^{\ell-1}\omega_i\quad\text{and}\quad p_i=\frac{\omega_i}{\Omega}.
\]
Then $p_1+\cdots+p_{\ell-1}=1$. A {\em random layering} is a layering $\lambda$ in which the values $\lambda(z)$, $z\in V^\circ$, are chosen independently and $\Prob(\lambda(z)=i)=p_i$ for every $z\in V^\circ$ and every $i\in[\ell-1]$.

\begin{lemma}\label{lem:second}
Suppose that $\ell\ge 2$, and let $\lambda$ be a random layering. Then for every heavy pair $(u,v)$, the probability that $(u,v)$ is bad in $L_\lambda$ is at most $1/32$.
\end{lemma}

\begin{proof}
Let $(u,v)$ be a heavy pair, and let $\cP=\cP(u,v)$ and $f=f(u,v)$. Recall that every $R=(v_0,v_1,\ldots,v_\ell)\in\cP$ is a path with $v_0=u$ and $v_\ell=v$ whose internal vertices are in $V^\circ$. For such an $R$, let
\[
\xi_R=k^{-\ell}\prod_{i=1}^{\ell-1}\frac{\mathbf{1}_{\{\lambda(v_i)=i\}}}{p_i},
\]
where $\mathbf{1}_{\{\lambda(v_i)=i\}}$ is equal to one if $\lambda(v_i)=i$ and to zero otherwise. Note that if $\xi_R>0$, then $\lambda(v_i)=i$ for every $0\le i\le\ell$, and so $R$ is a path from $u$ to $v$ in $L_\lambda$. Let
\[
M=\sum_{R\in\cP}\xi_R,\quad\text{and}\quad M_z=\sum_{R\in\cP:\ z\in R}\xi_R\ \text{ for every } z\in V^\circ,
\]
where we write $z\in R$ if $z$ is a vertex of $R$.

\begin{claim}\label{cl:var}
We have $\Ex[M]=f$ and $\Var(M)\le\Ex\bigl[\sum_{z\in V^\circ}M_z^2\bigr]$.
\end{claim}

\begin{proof}[Proof of Claim~\ref{cl:var}]
Let $R=(v_0,\ldots,v_\ell)\in\cP$. Since $v_1,\ldots,v_{\ell-1}$ are distinct vertices of $V^\circ$, the events $\{\lambda(v_i)=i\}$, $i\in[\ell-1]$, are independent, and so $\Ex[\xi_R]=k^{-\ell}$. Thus, $\Ex[M]=f$.

For two members $R$ and $R'$ of $\cP$, let $c(R,R')$ be the number of common internal vertices of $R$ and $R'$. If $c(R,R')=0$, then $\xi_R$ and $\xi_{R'}$ are determined by the values of $\lambda$ on two disjoint sets, and so they are independent. If $c(R,R')\ge 1$, then the covariance of $\xi_R$ and $\xi_{R'}$ is at most $\Ex[\xi_R\xi_{R'}]$, since $\xi_R$ and $\xi_{R'}$ are non-negative. Hence,
\[
\Var(M)\le\sum_{(R,R'):\ c(R,R')\ge 1}\Ex[\xi_R\xi_{R'}]\le\sum_{(R,R')}c(R,R')\,\Ex[\xi_R\xi_{R'}]=\Ex\Bigl[\sum_{z\in V^\circ}M_z^2\Bigr],
\]
where the sums are taken over ordered pairs $(R,R')$ of members of $\cP$, and the last equality holds since $\sum_{z\in V^\circ}M_z^2=\sum_{z\in V^\circ}\sum_{R\ni z}\sum_{R'\ni z}\xi_R\xi_{R'}$.
\end{proof}

\begin{claim}\label{cl:square}
We have $\Ex\bigl[\sum_{z\in V^\circ}M_z^2\bigr]\le 24C_0f^2/k$.
\end{claim}

\begin{proof}[Proof of Claim~\ref{cl:square}]
Let $R=(v_0,\ldots,v_\ell)$ and $R'=(v_0',\ldots,v_\ell')$ be two members of $\cP$, and let
\[
J(R,R')=\{i\in[\ell-1]:\ v_i=v_i'\}.
\]
If $v_i=v_j'$ for some $i,j\in[\ell-1]$ with $i\ne j$, then $\xi_R\xi_{R'}=0$, since $\lambda(v_i)$ cannot be equal to both $i$ and $j$. Otherwise, $c(R,R')=|J(R,R')|$, and the vertices $v_i$, $i\in[\ell-1]$, and $v_i'$, $i\in[\ell-1]\setminus J(R,R')$, are distinct, which implies that
\[
\Ex[\xi_R\xi_{R'}]=k^{-2\ell}\prod_{i\in J(R,R')}\frac{p_i}{p_i^2}\prod_{i\in[\ell-1]\setminus J(R,R')}\frac{p_i^2}{p_i^2}=k^{-2\ell}\prod_{i\in J(R,R')}\frac{1}{p_i}.
\]
Recall from the proof of Claim~\ref{cl:var} that $\Ex\bigl[\sum_{z\in V^\circ}M_z^2\bigr]=\sum_{(R,R')}c(R,R')\,\Ex[\xi_R\xi_{R'}]$. The pairs $(R,R')$ such that $v_i=v_j'$ for some $i\ne j$ contribute zero to this sum, and so do all other pairs with $J(R,R')=\emptyset$. For a fixed non-empty set $J$, including the pairs of the first kind with $J(R,R')=J$ can only increase the bound. Hence,
\[
\Ex\Bigl[\sum_{z\in V^\circ}M_z^2\Bigr]\le\sum_{R\in\cP}k^{-\ell}\sum_{\emptyset\ne J\subseteq[\ell-1]}|J|\Bigl(\prod_{i\in J}\frac{1}{p_i}\Bigr)\sum_{R'\in\cP:\ J(R,R')=J}k^{-\ell}.
\]

Fix $R=(v_0,\ldots,v_\ell)\in\cP$ and a non-empty set $J=\{j_1<j_2<\cdots<j_n\}\subseteq[\ell-1]$, and let $j_0=0$ and $j_{n+1}=\ell$. Let
\[
\beta(J)=\prod_{t=1}^{n+1}b_{j_t-j_{t-1}}.
\]
Every $R'\in\cP$ with $J(R,R')=J$ is the concatenation of walks $R_1',\ldots,R_{n+1}'$, where $R_t'$ is a walk of length $j_t-j_{t-1}$ from $v_{j_{t-1}}$ to $v_{j_t}$. By (i) of Lemma~\ref{lem:adm}, these walks are admissible. Thus, by (iii) of Lemma~\ref{lem:adm},
\[
\sum_{R'\in\cP:\ J(R,R')=J}k^{-\ell}\le\prod_{t=1}^{n+1}f_{j_t-j_{t-1}}\bigl(v_{j_{t-1}},v_{j_t}\bigr)\le\beta(J).
\]
Next, we show that
\[
\beta(J)\le b_ib_{\ell-i}\Bigl(\frac{C_0}{k}\Bigr)^{|J|-1}\quad\text{for every } i\in J.
\]
We use induction on $|J|$. If $J=\{i\}$, then $\beta(J)=b_ib_{\ell-i}$. Suppose that $|J|\ge 2$, and let $j\in J\setminus\{i\}$. Let $j^-$ be the largest element of $(J\cup\{0\})\setminus\{j\}$ which is smaller than $j$, and let $j^+$ be the smallest element of $(J\cup\{\ell\})\setminus\{j\}$ which is larger than $j$. Then, by (ii) of Lemma~\ref{lem:numbers},
\[
\beta(J)=\beta(J\setminus\{j\})\cdot\frac{b_{j-j^-}\,b_{j^+-j}}{b_{j^+-j^-}}\le\frac{C_0}{k}\,\beta(J\setminus\{j\}),
\]
and the assertion follows from the induction hypothesis.

Using $\sum_{R\in\cP}k^{-\ell}=f$ and the two bounds involving $\beta(J)$, writing $|J|=\sum_{i\in J}1$ and interchanging the sums over $i$ and $J$, we obtain
\[
\Ex\Bigl[\sum_{z\in V^\circ}M_z^2\Bigr]\le f\sum_{i=1}^{\ell-1}\ \sum_{J\subseteq[\ell-1]:\ i\in J}\beta(J)\prod_{j\in J}\frac{1}{p_j}\le f\sum_{i=1}^{\ell-1}\frac{b_ib_{\ell-i}}{p_i}\prod_{j\in[\ell-1]\setminus\{i\}}\Bigl(1+\frac{C_0}{kp_j}\Bigr).
\]
Now we estimate the right-hand side. By (iv) of Lemma~\ref{lem:numbers}, we have $\Omega\le 2$. Since $1+\min\{j,\ell-j\}\le 1+\ell/2\le\ell$, we have $1/p_j=\Omega/\omega_j\le 2\ell^2$ for every $j\in[\ell-1]$, and so $\sum_{j=1}^{\ell-1}1/p_j\le 2\ell^3$. Since $\ell\le 2000\ln k$ and $k\ge K$, the choice of $K$ implies that
\[
\prod_{j\in[\ell-1]\setminus\{i\}}\Bigl(1+\frac{C_0}{kp_j}\Bigr)\le\exp\Bigl(\frac{C_0}{k}\sum_{j=1}^{\ell-1}\frac{1}{p_j}\Bigr)\le\exp\Bigl(\frac{2C_0(2000\ln k)^3}{k}\Bigr)\le e^{2/3}<2.
\]
Moreover, by (ii) of Lemma~\ref{lem:numbers}, we have $b_ib_{\ell-i}\le C_0b_\ell\,\omega_i^2/k$ for every $i\in[\ell-1]$, and
\[
\sum_{i=1}^{\ell-1}\frac{\omega_i^2}{p_i}=\Omega\sum_{i=1}^{\ell-1}\omega_i=\Omega^2\le 4.
\]
Therefore,
\[
\Ex\Bigl[\sum_{z\in V^\circ}M_z^2\Bigr]\le 2f\cdot\frac{C_0b_\ell}{k}\cdot 4=\frac{8C_0fb_\ell}{k}\le\frac{24C_0f^2}{k},
\]
where the last inequality holds since $b_\ell\le 3f$ by Lemma~\ref{lem:avoid}. This proves Claim~\ref{cl:square}.
\end{proof}

Suppose that $(u,v)$ is bad in $L_\lambda$. Then there is a set $U\subseteq V\setminus\{u,v\}$ with $|U|\le 3a$ such that $L_\lambda-U$ contains no path from $u$ to $v$. Every $R\in\cP$ with $\xi_R>0$ is a path from $u$ to $v$ in $L_\lambda$. Thus, it contains a vertex of $U$, which is an internal vertex of $R$ and hence is in $V^\circ$. It follows that
\[
M\le\sum_{z\in U\cap V^\circ}M_z,\quad\text{and so}\quad M^2\le 3a\sum_{z\in V^\circ}M_z^2
\]
by the Cauchy--Schwarz inequality. Since $f^2\le 2(M-f)^2+2M^2$, we conclude that the inequality
\[
f^2\le 2(M-f)^2+6a\sum_{z\in V^\circ}M_z^2
\]
holds whenever $(u,v)$ is bad in $L_\lambda$. The right-hand side is always non-negative. Thus, by taking expectations and using Claims~\ref{cl:var} and~\ref{cl:square}, we obtain
\[
f^2\,\Prob\bigl((u,v)\text{ is bad in }L_\lambda\bigr)\le 2\Var(M)+6a\,\Ex\Bigl[\sum_{z\in V^\circ}M_z^2\Bigr]\le(2+6a)\frac{24C_0f^2}{k}\le\frac{192C_0a}{k}\,f^2.
\]
Since $f>0$, $k\ge Ka$ and $K\ge 10^4C_0$, the probability that $(u,v)$ is bad in $L_\lambda$ is at most $192/10^4<1/32$.
\end{proof}

\begin{lemma}\label{lem:layers}
There is an acyclic subdigraph $L$ of $F$ with $X\cup Y\subseteq V(L)$ such that no arc of $L$ has its head in $X$, no arc of $L$ has its tail in $Y$, and at most $a^2$ pairs $(u,v)\in X\times Y$ are bad in $L$.
\end{lemma}

\begin{proof}
Suppose first that $\ell=1$. Let $L$ be the digraph with vertex set $X\cup Y$ whose arcs are the arcs of $F$ from $X$ to $Y$. Clearly, $L$ is acyclic, no arc of $L$ has its head in $X$ and no arc of $L$ has its tail in $Y$. If $(u,v)$ is a heavy pair, then $f_1(u,v)\ge b_1/2>0$, and so $uv$ is an arc of $L$. Hence, $(u,v)$ is not bad in $L$. Thus, the number of bad pairs is at most the number of light pairs, which is at most $a^2/2$.

Now suppose that $\ell\ge 2$, and let $\lambda$ be a random layering. Since $|X\times Y|=16a^2$ and at most $a^2/2$ pairs are light, by Lemma~\ref{lem:second}, the expected number of pairs which are bad in $L_\lambda$ is at most $a^2/2+16a^2/32=a^2$. Hence, there is a layering $\lambda$ such that at most $a^2$ pairs are bad in $L_\lambda$, and we let $L=L_\lambda$.
\end{proof}

Now we are ready to prove Theorem~\ref{thm:local}.

\begin{proof}[Proof of Theorem~\ref{thm:local}]
Let $L$ be as in Lemma~\ref{lem:layers}. Since at most $a^2$ pairs are bad in $L$, at most $a^2/(a+1)<a$ vertices of $X$ are in more than $a$ bad pairs, and the same holds for $Y$. Since $|X|=|Y|=4a$, there are sets $P\subseteq X$ and $Q\subseteq Y$ with $|P|=|Q|=3a$ such that every vertex of $P\cup Q$ is in at most $a$ bad pairs. Then $P$ and $Q$ are disjoint, and (i) of Theorem~\ref{thm:local} holds by the choice of $L$.

To prove (ii), let $P'\subseteq P$ and $Q'\subseteq Q$ with $|P'|=|Q'|=s$, where $2a\le s\le 3a$. Let $U\subseteq V(L)$ be a set with $|U|<s$. Then $P'\setminus U$ and $Q'\setminus U$ are not empty. Moreover, since $P'$ and $Q'$ are disjoint, we have
\[
|P'\setminus U|+|Q'\setminus U|\ge 2s-|U|\ge s+1>2a.
\]
Hence, $|P'\setminus U|>a$ or $|Q'\setminus U|>a$. Suppose that $|P'\setminus U|>a$, and let $q\in Q'\setminus U$. Since $q$ is in at most $a$ bad pairs, there is a vertex $p\in P'\setminus U$ such that $(p,q)$ is not bad in $L$. Since $U\subseteq V(L)\setminus\{p,q\}$ and $|U|<s\le 3a$, the digraph $L-U$ contains a path from $p$ to $q$. If $|Q'\setminus U|>a$, then we obtain such a path in the same way by choosing a vertex $p\in P'\setminus U$ first. Thus, in both cases $L-U$ contains a path from $P'\setminus U$ to $Q'\setminus U$. By Theorem~\ref{thm:menger}, $L$ contains $s$ pairwise vertex-disjoint paths from $P'$ to $Q'$. Since $|P'|=|Q'|=s$, these paths form a linkage from $P'$ to $Q'$ in $L$. This completes the proof of Theorem~\ref{thm:local}.
\end{proof}

\section*{AI Declaration}

This paper continues the work of the first and third authors on the function $f_2$. The bound $f_2(a)\le 2a^3+2$ was proved in the first version of \cite{AS} (arXiv:2606.08401v1, June 2026), and no AI tool was used in that work. This bound was improved to $12000a^2$ in the second version of \cite{AS}, and the use of AI tools in that version is described there.

The linear bound of Theorem~\ref{thm:main} was obtained by the second author, who used OpenAI's \mbox{GPT-6.3}~Astra to develop and to check the mathematical arguments, to search the literature. The manuscript was then rewritten, and the proofs were checked again, by the authors. The authors have verified all statements and proofs in this paper, and they take full responsibility for its content.

\end{document}